\documentclass[11pt]{amsart}

\usepackage[T1]{fontenc}
\usepackage{lmodern}
\usepackage{amsmath,amssymb}
\usepackage{tikz}
\usepackage[hidelinks]{hyperref}

\newtheorem{theorem}{Theorem}[section]
\newtheorem{proposition}[theorem]{Proposition}
\newtheorem{lemma}[theorem]{Lemma}
\newtheorem{corollary}[theorem]{Corollary}
\newtheorem*{maintheorem}{Main Theorem}

\theoremstyle{remark}
\newtheorem{remark}[theorem]{Remark}
\newtheorem{example}[theorem]{Example}
\numberwithin{equation}{section}
\newcommand{\vareps}{\varepsilon}
\newcommand{\ii}{\mathrm{i}}
\newcommand{\ZZ}{\mathbb{Z}}
\newcommand{\QQ}{\mathbb{Q}}
\newcommand{\CC}{\mathbb{C}}
\newcommand{\TT}{\mathbb{T}}

\title[B{\"o}r{\"o}czky configurations and containment]{B{\"o}r{\"o}czky configurations and the containment problem}

\author{Anna Garncarz}
\address{Department of Mathematics, University of the National Education Commission, Krak\'ow, Poland}
\email{anna.garncarz1@student.up.krakow.pl}
\author{Tomasz Szemberg}
\address{Department of Mathematics, University of the National Education Commission, Krak\'ow, Poland}
\email{tomasz.szemberg@gmail.com}


\begin{document}

\begin{abstract}
For $n\geq3$, let $I_n$ be the ideal of the $\lfloor n(n-3)/6\rfloor+1$ triple points of the B{\"o}r{\"o}czky arrangement of $n$ real lines.
We prove that the line product $F_n$ lies in $I_n^{(3)}\setminus I_n^2$ for every $n\geq12$.
After a projectivity, the line equations are written in terms of $n$th roots of unity, and the triple points correspond to triples of distinct $n$th roots of unity with product one.
Using Schur polynomials in three variables, we give explicit homogeneous generators of $I_n$ with integer coefficients and determine its initial degree $\alpha(I_n)=\lfloor n/2\rfloor-1$ for every $n\geq4$.
We prove the noncontainment without computer calculations by comparing discriminant-weighted evaluations on two sets of points obtained from triples of roots of unity.
\end{abstract}

\maketitle

\section{Introduction}
\label{sec:introduction}

Let $\mathcal Z\subset\mathbb P^2$ be a finite set of points over $\CC$, and let $I\subset\CC[X,Y,Z]$ be its homogeneous vanishing ideal.
For an integer $m\geq1$, the $m$th symbolic power of $I$ is
$$
I^{(m)}=\bigcap_{P\in\mathcal Z}I_P^m,
$$
where $I_P$ denotes the ideal of the point $P$.
Equivalently, $I^{(m)}$ is spanned by the forms that vanish to order at least $m$ at every point of $\mathcal Z$.
The ordinary power $I^m$ is always contained in $I^{(m)}$, and the containment problem asks for which $m$ and $r$ one has $I^{(m)}\subseteq I^r$.
Ein, Lazarsfeld and Smith~\cite{EinLazarsfeldSmith2001} and Hochster and Huneke~\cite{HochsterHuneke2002} proved that $I^{(2r)}\subseteq I^r$ for all $r\geq1$.
In particular $I^{(4)}\subseteq I^2$, and Huneke asked whether even $I^{(3)}\subseteq I^2$ holds for every finite set of points in $\mathbb P^2$.

The first negative answer to this question was given by Dumnicki, Szemberg and Tutaj-Gasi{\'n}ska~\cite{DumnickiSzembergTutajGasinska2013}, using the triple points of a Fermat arrangement of lines, which is not defined over $\mathbb R$.
A counterexample over the reals was given by Czapli{\'n}ski et al.~\cite{Czaplinski2016}, namely the $19$ triple points of the B{\"o}r{\"o}czky arrangement of $12$ lines.
For every $n\geq3$, B{\"o}r{\"o}czky's construction, as described by F{\"u}redi and Pal\'asti~\cite{FurediPalasti1984}, gives $n$ real lines intersecting only in double points and in  $\lfloor n(n-3)/6\rfloor+1$ triple points.
We call the set $B_n$ of these triple points the B{\"o}r{\"o}czky configuration and write $I_n$ for its ideal.

\begin{figure}[!htbp]
\centering
\newcommand{\boroczkyfigure}[1]{%
  \begin{tikzpicture}[x=.79cm,y=.79cm]
    \clip (-1.68,-2.74) rectangle (3.08,2.74);
    \pgfmathtruncatemacro{\lastindex}{#1-1}
    \foreach \lineindex in {0,...,\lastindex} {
      \pgfmathsetmacro{\angleu}{180*\lineindex/#1}
      \pgfmathsetmacro{\offsetx}{sin(3*\angleu)*sin(\angleu)}
      \pgfmathsetmacro{\offsety}{sin(3*\angleu)*cos(\angleu)}
      \draw[black!55,line width=.38pt]
        ({\offsetx-5*cos(\angleu)},{\offsety+5*sin(\angleu)}) --
        ({\offsetx+5*cos(\angleu)},{\offsety-5*sin(\angleu)});
    }
    \foreach \indexa in {0,...,\lastindex} {
      \foreach \indexb in {0,...,\lastindex} {
        \pgfmathtruncatemacro{\indexc}{mod(2*#1-\indexa-\indexb,#1)}
        \ifnum\indexa<\indexb\relax
          \ifnum\indexb<\indexc\relax
            \pgfmathsetmacro{\pointx}{cos(360*\indexa/#1)+cos(360*\indexb/#1)+cos(360*\indexc/#1)}
            \pgfmathsetmacro{\pointy}{sin(360*\indexa/#1)+sin(360*\indexb/#1)+sin(360*\indexc/#1)}
            \filldraw[fill=black,draw=white,line width=.32pt]
              (\pointx,\pointy) circle[radius=1.5pt];
          \fi
        \fi
      }
    }
  \end{tikzpicture}%
}
\begin{tabular}{@{}c@{\hspace{1.15cm}}c@{}}
  \boroczkyfigure{12} & \boroczkyfigure{20}\\[2pt]
  \small $B_{12}$ ($19$ points) & \small $B_{20}$ ($57$ points)
\end{tabular}
\caption{B{\"o}r{\"o}czky arrangements of $12$ and $20$ lines in the real affine chart, drawn at the same scale. The black dots mark the triple points.}
\label{fig:boroczky-arrangements}
\end{figure}
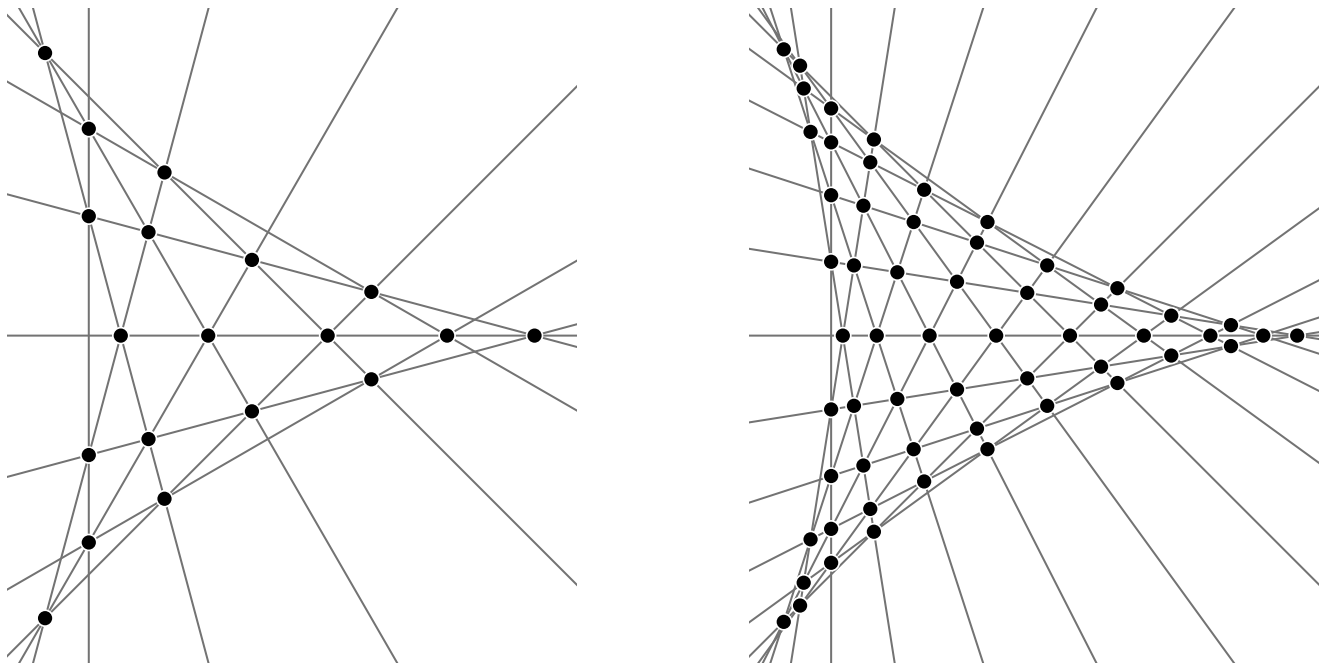

Kabat~\cite{Kabat2023} established that $n=12$ is the smallest value for which $I_n^{(3)}\not\subseteq I_n^2$.
In their first open problem, Kettinger and Roshan Zamir~\cite{KettingerRoshanZamir2027} asked for a proof of noncontainment that does not rely on computer computations.
We answer this question for every $n\geq12$ and, at the same time, determine explicit homogeneous generators of $I_n$ and its initial degree.
Figure~\ref{fig:boroczky-arrangements} shows the configurations $B_{12}$ and $B_{20}$ in their real line arrangements.

Our main result provides a proof without computer calculations of the noncontainment for all $n\geq12$. We show that the line product is an element contained in $I_n^{(3)}$ and not contained in $I_n^2$.

\begin{maintheorem}
For every $n\geq12$, the product $F_n$ of the $n$ lines of the B{\"o}r{\"o}czky arrangement satisfies
$$
F_n\in I_n^{(3)}\setminus I_n^2.
$$
In particular $I_n^{(3)}\not\subseteq I_n^2$.
\end{maintheorem}

The membership $F_n\in I_n^{(3)}$ is immediate, since exactly three of the lines pass through each point of $B_n$.
The difficulty is to show $F_n\notin I_n^2$.
Degree considerations alone do not suffice, since $\alpha(I_n^2)=2\lfloor n/2\rfloor-2<n$ for every $n\geq4$, as shown in Corollary~\ref{cor:initial-degree}.

The main tool is a change of coordinates, explained in Section~\ref{sec:cyclotomic-coordinates}, after which the line equations are written in terms of $n$th roots of unity.
A point $[X:Y:1]$ lies on the line indexed by an $n$th root of unity $\zeta$ precisely when $\zeta$ is a root of the incidence cubic $T^3-XT^2+YT-1$.
Hence a point lies on three lines precisely when the roots of its cubic are three distinct $n$th roots of unity, and its affine coordinates are the first two elementary symmetric functions of these roots.
Subsection~\ref{subsec:torus-quotient} describes the resulting quotient of the torus $z_1z_2z_3=1$ by the permutations of the three roots.
Its branch curve is the zero locus of the discriminant of the incidence cubic, and its trace on the real affine chart is the deltoid to which all lines of the arrangement are tangent.

The proof of $F_n\notin I_n^2$ compares two averages of point evaluations, weighted by this discriminant.
The two sets of points are the fibers over two of the three cusps of the branch curve, under the map of the coefficient plane induced by raising the roots of the incidence cubic to the $n$th power.
Removing the branch curve from the fiber over the third cusp gives $B_n$.
The two averages agree for every degree-$n$ element of $I_n^2$, while their values on $F_n$ are nonzero and opposite.

The appearance of elementary symmetric functions places Schur polynomials in three variables at the centre of the computation.
In Section~\ref{sec:triple-point-ideal} we use them, together with characters of the group $(\ZZ/n\ZZ)^2$, to find explicit generators of $I_n$.
Section~\ref{sec:noncontainment} expresses $F_n$ and the generators in the root coordinates and uses the resulting evaluation formulas to prove the Main Theorem.

Throughout, the initial degree of a nonzero homogeneous ideal $I$ is $\alpha(I)=\min\{d\mid I_d\neq0\}$.

\section{The B{\"o}r{\"o}czky arrangement in cyclotomic coordinates}
\label{sec:cyclotomic-coordinates}

Let $n\geq 3$ and set $\vareps=\exp(2\ii\pi/n)$.
We use $s,t,u$ for classes in $\ZZ/n\ZZ$ and write $\vareps^s,\vareps^t,\vareps^u$ for the corresponding roots of unity.
For each $u$ we put $\varphi_u=\pi u/n$, where $u$ also denotes an integer representative of its class.
Replacing $u$ by $u+n$ changes $\varphi_u$ by $\pi$, which only multiplies the equation below by $-1$.

In real homogeneous coordinates $[x:y:z]$, let $P(\theta)=[\cos\theta:\sin\theta:1]$.
The line $\widetilde L_u$ in Example~2 of F{\"u}redi and Pal\'asti~\cite[p.~563]{FurediPalasti1984} is the chord joining $P(2\varphi_u)$ and $P(\pi-4\varphi_u)$, with the tangent used for coincident endpoints.
The unit vector $(\sin\varphi_u,\cos\varphi_u)$, at angle $\pi/2-\varphi_u$, has scalar product $\sin(3\varphi_u)$ with both endpoints, since
$$
\sin\varphi_u\cos2\varphi_u+\cos\varphi_u\sin2\varphi_u
=-\sin\varphi_u\cos4\varphi_u+\cos\varphi_u\sin4\varphi_u
=\sin3\varphi_u.
$$
This gives the equation
$$
\widetilde L_u\colon\ \sin(\varphi_u)x+\cos(\varphi_u)y-\sin(3\varphi_u)z=0.
$$
If the endpoints coincide, then $6\varphi_u\equiv\pi\pmod{2\pi}$, so $\sin(3\varphi_u)=\pm1$.
The line is then at distance one from the origin, so it meets the unit circle only at the common endpoint and the same equation gives the tangent.

Over $\CC$ we use the following change of coordinates
$$X=x+iy,\;\; Y=x-iy,\;\; Z=z.$$
For each $u\in\ZZ/n\ZZ$ we consider the line
$$
L_u\colon\ \ell_u(X,Y,Z)=\vareps^{2u}X-\vareps^uY+(1-\vareps^{3u})Z=0.
$$
Using $\vareps^u=e^{2\ii\varphi_u}$ gives
$$
\begin{aligned}
\ell_u(x+\ii y,x-\ii y,z)
&=(\vareps^{2u}-\vareps^u)x
  +\ii(\vareps^{2u}+\vareps^u)y+(1-\vareps^{3u})z\\
&=2\ii e^{3\ii\varphi_u}
  \bigl(\sin(\varphi_u)x+\cos(\varphi_u)y-\sin(3\varphi_u)z\bigr).
\end{aligned}
$$
Thus $M$ sends the complexification of $\widetilde L_u$ to $L_u$ for each $u$.
The resulting arrangement $\mathcal L_n=\{L_u\mid u\in\ZZ/n\ZZ\}$ is defined over $\QQ(\vareps)$.

\begin{remark}
\label{rem:field-change}
Neither the projectivity nor the passage from $\mathbb R$ to $\CC$ affects the containment problem.
A linear change of coordinates is a graded ring automorphism, so it carries the ideal of a finite set of points, together with its symbolic and ordinary powers, to the corresponding ideals of the image.
If $\widetilde I\subset\mathbb R[x,y,z]$ is the ideal of a finite set of real points, then $\widetilde I\otimes_{\mathbb R}\CC$ is the ideal of the same points over $\CC$, and the same holds for symbolic and ordinary powers.
Since $\CC$ is faithfully flat over $\mathbb R$, the containment $\widetilde I^{(3)}\subseteq\widetilde I^2$ holds over $\mathbb R$ if and only if it holds over $\CC$.
Moreover, the pullback under the coordinate change of the product of the $\ell_u$ is a nonzero complex scalar multiple of the product of the original real line equations, by the calculation above.
Membership or nonmembership of that product in the ordinary square is therefore preserved as well.
Hence the results below apply to the real configurations of F{\"u}redi and Pal\'asti.
\end{remark}

\begin{proposition}
\label{prop:triple-points}
The lines of $\mathcal L_n$ are pairwise distinct.
They intersect either in pairs or in triples; no point of the plane is contained in four or more of them.
The points lying on three lines correspond bijectively to the unordered triples $\{s,t,u\}$ of distinct classes in $\ZZ/n\ZZ$ with $s+t+u=0$.
If the lines through a triple point correspond to $\{s,t,u\}$, then their intersection point is
$$
P_{s,t,u}=\bigl[\vareps^s+\vareps^t+\vareps^u:
\vareps^{s+t}+\vareps^{s+u}+\vareps^{t+u}:1\bigr].
$$
\end{proposition}

\begin{proof}
The line $L_u$ meets the line at infinity ($Z=0$) at $[1:\vareps^u:0]$, so the lines are distinct and their pairwise intersections are affine (we may assume $Z=1$).

A point $P=[X:Y:1]$ lies on the line $L_u$, iff its coordinates satisfy the equation of the line, i.e.,
$$\vareps^{2u}X-\vareps^{u}Y+1-\vareps^{3u}=0.$$
This is equivalent to $\vareps^u$ being a root of
$$
g_P(T)=T^3-XT^2+YT-1.
$$
Hence at most three lines pass through a given point $P$.
If $P$ is contained in two distinct lines $L_s$ and $L_t$, the remaining root of $g_P(T)$ is $\vareps^{-s-t}$ because the product of the roots is $1$.
This gives a third line precisely when $-s-t$ is distinct from $s$ and $t$.

Conversely, let $s,t,u$ be distinct classes with $s+t+u=0$.
The cubic $(T-\vareps^s)(T-\vareps^t)(T-\vareps^u)$ has constant term $-\vareps^{s+t+u}=-1$, so it equals $g_P$ for the point $P=[X:Y:1]$ whose coordinates are the first two elementary symmetric functions of $\vareps^s,\vareps^t,\vareps^u$.
This is the displayed point $P_{s,t,u}$.
It lies on $L_s$, $L_t$ and $L_u$, and on no other line of $\mathcal L_n$ because at most three lines pass through any point, so it determines the triple $\{s,t,u\}$.
\end{proof}

Let $B_n$ be the set of triple points of $\mathcal L_n$, and let $I_n\subset\CC[X,Y,Z]$ be its homogeneous vanishing ideal.

\begin{remark}
\label{rem:count}
The number of triple points is 
$$|B_n|=\lfloor n(n-3)/6\rfloor+1.$$ 
Indeed, there are $n^2$ ordered triples $(s,t,u)$ with $s+t+u=0$.
Since $s=t=u$ has $\gcd(n,3)$ solutions, inclusion--exclusion shows that exactly $3n-2\gcd(n,3)$ of them have at least two equal entries.
Dividing the remaining $n^2-3n+2\gcd(n,3)$ ordered triples by $6$ and distinguishing the cases $3\mid n$ and $3\nmid n$ gives the formula.
For example, $|B_{12}|=19$.
\end{remark}

The degree-$n$ form
$$
F_n=\prod_{u\in\ZZ/n\ZZ}\ell_u
$$
vanishes to order three at each point of $B_n$ because exactly three of its linear factors pass through that point.
Consequently $F_n\in I_n^{(3)}$.

\subsection{The torus quotient and its branch curve}
\label{subsec:torus-quotient}

Consider the smooth affine surface
$$
\TT=\{(z_1,z_2,z_3)\in\CC^3\mid z_1z_2z_3=1\}.
$$
Projection to the first two coordinates identifies $\TT$ with the algebraic torus $(\CC^\times)^2$, with inverse $(z_1,z_2)\mapsto(z_1,z_2,(z_1z_2)^{-1})$.
The coefficient map
$$
\rho\colon \TT\longrightarrow\mathbb A^2_{\CC},\qquad
(z_1,z_2,z_3)\longmapsto
(z_1+z_2+z_3,\ z_1z_2+z_1z_3+z_2z_3)
$$
is the quotient for the action of $S_3$ by permuting the roots.
Indeed, one can average any polynomial representative of an invariant function on $\TT$ to make it symmetric.
The fundamental theorem of symmetric polynomials then gives $\CC[\TT]^{S_3}=\CC[X,Y]$, since the third elementary symmetric function is one.
The coordinates $X,Y$ are algebraically independent because $\rho$ is onto, as can be seen by taking the roots of $g_P$.
This is the type $A_2$ Weyl group quotient of the diagonal torus of $\mathrm{SL}_3(\CC)$.

The map is finite and flat of degree six.
Indeed, it is classical that $\CC[z_1,z_2,z_3]$ is a free module over the ring of symmetric polynomials, with basis $z_1^iz_2^j$ for $0\leq i\leq2$ and $0\leq j\leq1$.
Since $\CC[\TT]=\CC[z_1,z_2,z_3]/(z_1z_2z_3-1)$, setting the third elementary symmetric function equal to one shows that $\CC[\TT]$ is a free $\CC[X,Y]$-module with the same six basis elements.

Let $\Delta(z)=\prod_{i<j}(z_i-z_j)$.
The ramification curves are $R_{ij}=\{z_i=z_j\}\subset \TT$ and their common image is the branch curve $\mathcal D$ of repeated-root cubics.
Its equation is the discriminant
\begin{equation}
\label{eq:cubic-discriminant}
\delta(X,Y)=\operatorname{disc}(g_P)
=X^2Y^2-4X^3-4Y^3+18XY-27.
\end{equation}
The identity $\rho^*\delta=\Delta^2$ gives $\rho^*\mathcal D=2(R_{12}+R_{13}+R_{23})$ as divisors.
Differentiating $X=\sum_i z_i$ and $Y=\sum_i z_i^{-1}$ in the torus coordinates $z_1,z_2$ also gives
$$
\rho^*(dX\wedge dY)=\Delta(z)\,\frac{dz_1}{z_1}\wedge\frac{dz_2}{z_2}.
$$
Over $\mathbb A^2_{\CC}\setminus\mathcal D$ the cover is \'etale with six orderings of the roots.
At a cubic with one double root, the transposition exchanging the two equal roots is the stabilizer.
After relabelling, take $b=z_3$ to be the simple root and $v=z_1-z_2$.
These give local analytic coordinates on $\TT$, and the stabilizer acts by $(b,v)\mapsto(b,-v)$.
Thus in suitable local coordinates the quotient takes the form $(b,v)\mapsto(b,v^2)$, and the fiber consists of three points, each with multiplicity two.

Each $R_{ij}$ maps to $\mathcal D$ by the same parametrization
\begin{equation}
\label{eq:complex-discriminant-parameter}
\nu(a)=(2a+a^{-2},\,a^2+2a^{-1}),
\qquad a\in\CC^\times.
\end{equation}
There is a unique repeated root, so this finite map is birational and gives the normalization of $\mathcal D$.
The three ramification curves meet at $(\eta,\eta,\eta)$ for $\eta^3=1$.
These points map to the three cusps $\kappa_\eta=(3\eta,3\eta^{-1})$, each with a single point of multiplicity six in its fiber.
For the cusp equation, translate $T$ by $X/3$ to obtain a cubic $U^3+pU+q$.
Here $p=Y-X^2/3$ and $q=-1+XY/3-2X^3/27$ are local coordinates at each $\kappa_\eta$, since their Jacobian determinant is $-Y/3$.
The local equation of $\mathcal D$ is therefore $4p^3+27q^2=0$.
Away from these points it is smooth by the local double-root description.

For $a\in\CC^\times$, the image of the curve $\{z_1=a\}\subset \TT$ is the line $g_P(a)=0$.
It passes through $\nu(a)$ and has slope $a$ in the affine $(X,Y)$-plane.
Since $\nu'(a)=2(1-a^{-3})(1,a)$, this is the tangent line to $\mathcal D$ at $\nu(a)$, with the same limiting tangent at a cusp.
In particular the B{\"o}r{\"o}czky lines are the tangents indexed by $a\in\mu_n$, where $\mu_n$ denotes the group of $n$th roots of unity.
Writing $T_n=\{z\in \TT\mid z_i^n=1\text{ for all }i\}$, Proposition~\ref{prop:triple-points} identifies $B_n$ with the image of the distinct-root part of $T_n$ under $\rho$.

\subsection{The deltoid in the real affine chart}
\label{subsec:deltoid}

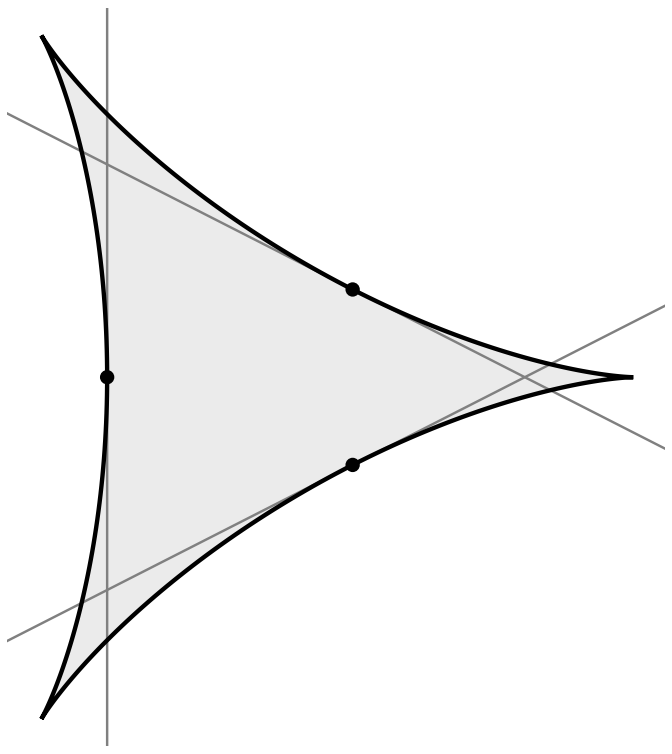
\begin{figure}[!htbp]
\centering
\begin{tikzpicture}[x=.87cm,y=.87cm]
  \clip (-1.76,-2.80) rectangle (3.24,2.80);
  \def\deltoidpath{%
    plot[domain=0:360,samples=361,variable=\param]
      ({2*cos(\param)+cos(2*\param)},{2*sin(\param)-sin(2*\param)}) -- cycle}
  \fill[black!8] \deltoidpath;
  \foreach \lineindex in {3,10,17} {
    \pgfmathsetmacro{\angleu}{180*\lineindex/20}
    \pgfmathsetmacro{\offsetx}{sin(3*\angleu)*sin(\angleu)}
    \pgfmathsetmacro{\offsety}{sin(3*\angleu)*cos(\angleu)}
    \draw[black!50,line width=.46pt]
      ({\offsetx-5*cos(\angleu)},{\offsety+5*sin(\angleu)}) --
      ({\offsetx+5*cos(\angleu)},{\offsety-5*sin(\angleu)});
  }
  \draw[line width=.82pt] \deltoidpath;
  \foreach \lineindex in {3,10,17} {
    \pgfmathsetmacro{\param}{360*\lineindex/20}
    \fill ({2*cos(\param)+cos(2*\param)},{2*sin(\param)-sin(2*\param)})
      circle[radius=1.35pt];
  }
\end{tikzpicture}
\caption{The deltoid $Q=0$ and its shaded interior in the real affine chart.
The grey lines are three lines from the $20$-line arrangement, and the dots mark their points of tangency.}
\label{fig:deltoid}
\end{figure}

In the real affine chart write $w=x+\ii y$, so that $(X,Y)=(w,\overline w)$, and set $g_w(T)=T^3-wT^2+\overline wT-1$.
In these coordinates the branch curve has equation
\begin{equation}
\label{eq:deltoid-quartic}
Q(x,y)=\delta(w,\overline w)
=(x^2+y^2)^2-8(x^3-3xy^2)+18(x^2+y^2)-27.
\end{equation}
The identity $T^3\overline{g_w(1/\overline T)}=-g_w(T)$ shows that the roots of $g_w$ are invariant, with multiplicities, under $a\mapsto 1/\overline a$.
Any repeated root $a$ lies on the unit circle, since otherwise its reciprocal conjugate would also be repeated.
Conversely, for $a=e^{\ii t}$ the point $\nu(a)$ from \eqref{eq:complex-discriminant-parameter} lies in the real chart, with
$$
w=2e^{\ii t}+e^{-2\ii t},\qquad 0\leq t<2\pi.
$$
This is the deltoid, or three-cusped hypocycloid, shown in Figure~\ref{fig:deltoid}.
The tangency statement of Subsection~\ref{subsec:torus-quotient} gives the envelope of the real lines.
For arrangements of deltoid tangents with equally spaced directions, see also \cite[Section~2]{GarciaEscudero2023}.

The compact torus $K=\{z\in \TT\mid |z_i|=1\text{ for all }i\}$ maps under $\rho$ to the closed deltoid $\{Q\leq0\}$.
The quotient $K/S_3$ thus identifies with this closed region in the real chart.
This is the compact torus quotient of type $A_2$~\cite[Example~2.5]{HubertMetzlaffRiener2024}.
For three distinct unit roots $z_j=e^{\ii t_j}$ of $g_w$, the product relation $z_1z_2z_3=1$ gives
$$
Q(x,y)=-64\prod_{j<k}\sin^2\!\left(\frac{t_j-t_k}{2}\right)<0.
$$
If a root lies off the unit circle, the roots have the form $ra,r^{-1}a,a^{-2}$ with $r>1$ and $|a|=1$.
Their discriminant is
$$
(r-r^{-1})^2\bigl(a^3+a^{-3}-r-r^{-1}\bigr)^2>0,
$$
since $a^3+a^{-3}\leq2<r+r^{-1}$.
The case $Q=0$ is the repeated-root case described above.
Thus each $B_n$ lies in the interior $Q<0$.
For any triple of distinct unit roots with product one, we can approximate its first two entries by $n$th roots of unity and take the third to be the inverse of their product.
For all sufficiently large $n$ the approximating roots are distinct, so Proposition~\ref{prop:triple-points} gives a point of $B_n$ approaching their sum.
Triples with repeated roots are limits of triples with distinct roots, so $\operatorname{dist}(w,B_n)\to0$ for every $w$ in the closed deltoid.
These distance functions are $1$-Lipschitz and the closed deltoid is compact, so the convergence is uniform, and the sets $B_n$ converge to the closed deltoid in Hausdorff distance.

\section{The ideal of the triple points}
\label{sec:triple-point-ideal}

Let $R=\CC[X,Y,Z]$, $A=\CC[X,Y]$ and $N=n-3$.
For $n=3$, the unique triple point is $[0:0:1]$, so that $I_3=(X,Y)$.
For the explicit generator formulas below we assume $n\geq4$.
In this section we construct an explicit generating set for $I_n$, which is what we need, since $(I_n^2)_n$ is spanned by products of pairs of generators of $I_n$ multiplied by forms of the appropriate degrees.

Every point of $B_n$ lies in the chart $Z=1$.
For $d\geq0$ let $A_{\leq d}\subset A$ be the space of polynomials of total degree at most $d$, so that $A_{\leq0}\subset A_{\leq1}\subset\cdots$ is the degree filtration of $A$.
Dehomogenisation $f\mapsto f(X,Y,1)$ is an isomorphism $R_d\to A_{\leq d}$, and it identifies $(I_n)_d$ with the kernel of the evaluation map $A_{\leq d}\to\CC^{B_n}$.
Schur polynomials give a basis compatible with this filtration: for every $d$, the $S_{p,q}$ with $p+q\leq d$ form a basis of $A_{\leq d}$, see Lemma~\ref{lem:schur-basics}.
Their determinant expressions allow us to compute the relations among their restrictions to $B_n$ using characters of the group $T_n$ from Subsection~\ref{subsec:torus-quotient}.

The highest-degree homogeneous parts of these relations determine the image of $I_n$ modulo $Z$.
Lifting generators of this reduction gives explicit homogeneous generators of $I_n$.
Their degrees determine the initial degree of $I_n$ and show that $\alpha(I_n^2)<n$, placing $F_n$ above the initial degree of the ordinary square.

\subsection{Schur polynomials and characters}

For an integer $m$ and $z=(z_1,z_2,z_3)\in\TT$, we write $C_m=(z_1^m,z_2^m,z_3^m)^{\mathsf T}$ and set
$$
D(a,b,c)=\det(C_a,C_b,C_c).
$$
These are Laurent expressions on $\TT$; when the exponents $a,b,c$ are nonnegative, the determinant also defines a polynomial in $z_1,z_2,z_3$.
The Vandermonde determinant $D(2,1,0)$ equals $\Delta$ from Subsection~\ref{subsec:torus-quotient}.
If $z_i=z_j$, the corresponding rows of $D(a,b,c)$ coincide.
Thus, for nonnegative exponents, each factor $z_i-z_j$ divides the polynomial $D(a,b,c)$, so their product $\Delta$ divides it as well.
The quotient is symmetric because a transposition of two variables changes the sign of both determinants.

The Schur polynomial in three variables indexed by a partition
$\lambda_1\geq\lambda_2\geq\lambda_3\geq0$ is
$s_\lambda=D(\lambda_1+2,\lambda_2+1,\lambda_3)/\Delta$.
By the fundamental theorem on symmetric polynomials, $s_\lambda$ is a polynomial with integer coefficients in the elementary symmetric polynomials of $z_1,z_2,z_3$.
We take the partition $(p+q,q,0)$ with $p,q\geq0$ and substitute $1$ for $z_1z_2z_3$.
This gives a polynomial $S_{p,q}\in\ZZ[X,Y]$ in the elementary symmetric coordinates
$$
X=z_1+z_2+z_3,
\qquad
Y=z_1z_2+z_1z_3+z_2z_3.
$$
Thus, for distinct $z_1,z_2,z_3$ with $z_1z_2z_3=1$, we have
\begin{equation}
\label{eq:schur-determinant}
S_{p,q}(X,Y)=\frac{D(p+q+2,q+1,0)}{\Delta}.
\end{equation}
In fact $\Delta\,\rho^*S_{p,q}=D(p+q+2,q+1,0)$ holds on all of $\TT$, because $s_\lambda\Delta=D(\lambda_1+2,\lambda_2+1,\lambda_3)$ is an identity of polynomials.
Division by $\Delta$ removes its alternating factor and descends the quotient to the coefficient plane.
On the distinct-root part of $T_n$ this gives the values of $S_{p,q}$ at the corresponding points of $B_n$.

\begin{lemma}
\label{lem:schur-basics}
For all $p,q\geq0$ the polynomials $S_{p,q}\in\ZZ[X,Y]$ satisfy the following recurrences:
$$
\begin{aligned}
X S_{p,q}&=S_{p+1,q}+S_{p-1,q+1}+S_{p,q-1},\\
Y S_{p,q}&=S_{p,q+1}+S_{p+1,q-1}+S_{p-1,q},
\end{aligned}
$$
where terms with a negative index are zero.
The highest-degree part of $S_{p,q}$ is $X^pY^q$, so for every $d\geq0$ the $S_{p,q}$ with $p+q\leq d$ form a basis of $A_{\leq d}$.
Moreover, $S_{p,q}(Y,X)=S_{q,p}(X,Y)$.
\end{lemma}

\begin{proof}
Let $w$ be an indeterminate.
Each row $j$ of the matrix with columns $C_a+wC_{a+1}$, $C_b+wC_{b+1}$ and $C_c+wC_{c+1}$ has a common factor $1+wz_j$.
Factoring it out of every row gives
$$
\begin{aligned}
&\det(C_a+wC_{a+1},\,C_b+wC_{b+1},\,C_c+wC_{c+1})\\
&\qquad=\prod_{j=1}^3(1+wz_j)D(a,b,c)\\
&\qquad=(1+wX+w^2Y+w^3z_1z_2z_3)D(a,b,c).
\end{aligned}
$$
Expanding the left-hand side by multilinearity in the three columns gives eight determinants, one for each choice of $C_a$ or $wC_{a+1}$ in the first column, $C_b$ or $wC_{b+1}$ in the second and $C_c$ or $wC_{c+1}$ in the third.
The terms containing exactly one factor $w$ are $w\,D(a+1,b,c)$, $w\,D(a,b+1,c)$ and $w\,D(a,b,c+1)$, and those containing exactly two are $w^2D(a+1,b+1,c)$, $w^2D(a+1,b,c+1)$ and $w^2D(a,b+1,c+1)$.
Comparing coefficients gives recurrences
$$
\begin{aligned}
X D(a,b,c)
 &=D(a+1,b,c)+D(a,b+1,c)+D(a,b,c+1),\\
Y D(a,b,c)
 &=D(a+1,b+1,c)+D(a+1,b,c+1)+D(a,b+1,c+1).
\end{aligned}
$$
Now we take $(a,b,c)=(p+q+2,q+1,0)$.
Whenever the last exponent becomes one, we factor $z_j$ out of row $j$ and use $z_1z_2z_3=1$.
For instance, $D(p+q+2,q+1,1)$ becomes $D(p+q+1,q,0)$.
A term with a negative index corresponds to a determinant with two equal columns, so it is zero.
By \eqref{eq:schur-determinant}, dividing by $\Delta$ shows that the two recurrences hold after pulling back by $\rho$, at every point of $\TT$ with distinct coordinates.
These points are dense in $\TT$, so the pulled-back recurrences hold on all of $\TT$.
Since $\rho$ is onto, $\rho^*$ is injective (Subsection~\ref{subsec:torus-quotient}), and the recurrences hold in $\ZZ[X,Y]$.

For $p>0$, the first recurrence applied to $S_{p-1,q}$ gives
$$
S_{p,q}=XS_{p-1,q}-S_{p-2,q+1}-S_{p-1,q-1},
$$
and the two correction terms have index sums strictly less than $p+q$.
For $p=0$ and $q>0$, the second recurrence applied to $S_{0,q-1}$ gives $S_{0,q}=YS_{0,q-1}-S_{1,q-2}$, with a correction term of index sum $q-1$.
Induction on $p+q$, starting from $S_{0,0}=1$, therefore shows that the highest-degree part of $S_{p,q}$ is $X^pY^q$.
By induction on $d$, every monomial of degree at most $d$ is then a linear combination of the $S_{p,q}$ with $p+q\leq d$.
Since there are as many of these as there are monomials of degree at most $d$, they form a basis of $A_{\leq d}$.

Finally, put $S'_{p,q}(X,Y)=S_{q,p}(Y,X)$.
Interchanging $X$ with $Y$ in the two recurrences for the $S_{q,p}$ shows that the $S'_{p,q}$ satisfy the same two recurrences as the $S_{p,q}$, and $S'_{0,0}=1$.
The recurrences determine all $S_{p,q}$ from $S_{0,0}=1$ by the induction above, so $S'_{p,q}=S_{p,q}$.
\end{proof}

Starting from $S_{0,0}=1$, the recurrences give, for example, $S_{1,0}=X$, $S_{0,1}=Y$, $S_{2,0}=X^2-Y$ and $S_{1,1}=XY-1$.

The determinant formula also makes the evaluations on $T_n$ explicit.
A character of a finite abelian group is a group homomorphism to $\CC^\times$.
For an exponent triple $e=(e_1,e_2,e_3)\in\ZZ^3$ and a point $z=(z_1,z_2,z_3)\in T_n$ we write $\chi_e(z)=z_1^{e_1}z_2^{e_2}z_3^{e_3}$.
Thus $\chi_e$ is the Laurent monomial with exponent $e$ in the variables $z_1,z_2,z_3$ used above, evaluated at the points of $T_n$; negative exponents cause no problem, since the coordinates are roots of unity.
On $T_n$, the determinant $D(a,b,c)$ depends only on its three exponents modulo $n$.
We equip the space of complex-valued functions on $T_n$ with the inner product
$$
\langle f_1,f_2\rangle=\frac1{n^2}\sum_{z\in T_n}f_1(z)\overline{f_2(z)}.
$$
\begin{lemma}
\label{lem:characters}
The following statements hold.
\begin{enumerate}
\item[(i)]
The set $T_n$ is a subgroup of $\mu_n^3$, and
\begin{equation}\label{eq:iso}
(\ZZ/n\ZZ)^2\longrightarrow T_n,
\qquad
(s,t)\longmapsto(\vareps^s,\vareps^t,\vareps^{-s-t}),
\end{equation}
is a group isomorphism.
\item[(ii)]
For $e\in\ZZ^3$ the restriction of $\chi_e$ to $T_n$ is a character, and $\chi_e=\chi_{e'}$ on $T_n$ if and only if $e-e'\equiv(c,c,c)\pmod n$ for some $c\in\ZZ$.
\item[(iii)]
The $n^2$ characters $\chi_{(k,\ell,0)}$ with $0\leq k,\ell\leq n-1$ form an orthonormal basis of the space of functions on $T_n$.
\item[(iv)]
On $T_n$ we have
$$
D(e_1,e_2,e_3)=\sum_{\pi\in S_3}\operatorname{sgn}(\pi)\,\chi_{(e_{\pi(1)},e_{\pi(2)},e_{\pi(3)})},
$$
and this function does not change if the exponents $e_1,e_2,e_3$ are translated simultaneously modulo $n$ or permuted cyclically.
\end{enumerate}
\end{lemma}

\begin{proof}
(i)
The set $T_n$ is the kernel of the homomorphism $\mu_n^3\to\mu_n$ given by $(z_1,z_2,z_3)\mapsto z_1z_2z_3$.
Hence it is a subgroup of $\mu_n^3$ under coordinatewise multiplication.
The map in \eqref{eq:iso} is a homomorphism because $\vareps^{s+s'}=\vareps^s\vareps^{s'}$.
It is injective, since the first two coordinates determine $s$ and $t$ modulo $n$.
It is surjective, since every $(z_1,z_2,z_3)\in T_n$ has $z_1=\vareps^s$ and $z_2=\vareps^t$ for some $s,t$, and then $z_3=(z_1z_2)^{-1}=\vareps^{-s-t}$.

(ii)
The monomial $\chi_e$ is multiplicative in $z$, so its restriction to $T_n$ is a character.
Its values are
$$
\chi_e(\vareps^s,\vareps^t,\vareps^{-s-t})
=\vareps^{(e_1-e_3)s+(e_2-e_3)t}.
$$
Hence $\chi_e$ is determined by the pair $(e_1-e_3,e_2-e_3)$ modulo $n$, and evaluating at $(s,t)=(1,0)$ and $(0,1)$ recovers this pair.
Two exponent triples give the same pair precisely when they differ by $(c,c,c)$ modulo $n$.

(iii)
By (ii), the character $\chi_{(k,\ell,0)}$ takes the value $\vareps^{ks+\ell t}$ at the point with parameters $(s,t)$.
By (i) and the geometric-series identity,
$$
\langle\chi_{(k,\ell,0)},\chi_{(k',\ell',0)}\rangle
=\frac{1}{n^2}\sum_{s,t=0}^{n-1}
\vareps^{(k-k')s+(\ell-\ell')t}
=\delta_{k,k'}\delta_{\ell,\ell'}.
$$
Hence these $n^2$ characters are orthonormal, and in particular linearly independent.
Since $T_n$ has $n^2$ elements by (i), they form a basis.

(iv)
The displayed formula is the Leibniz expansion of $\det(z_i^{e_j})$.
A simultaneous translation by $c$ multiplies row $i$ by $z_i^c$, hence the determinant by $(z_1z_2z_3)^c=1$.
Changing an exponent by a multiple of $n$ does not change its values on $\mu_n$.
A cyclic permutation of the columns is an even permutation, so it does not change the determinant either.
\end{proof}

\begin{example}
\label{ex:n5}
Let $n=5$.
Adding $2$ to the exponent triple $(3,1,0)$ gives $(0,3,2)$ modulo $5$, and a cyclic permutation gives $(3,2,0)$.
These are the numerator exponents of $S_{1,0}$ and $S_{0,1}$, respectively, so the two determinants agree on $T_5$ by Lemma~\ref{lem:characters}(iv).
At a triple of distinct roots we can divide by the same nonzero $\Delta$, so $S_{1,0}$ and $S_{0,1}$ agree on $B_5$ by \eqref{eq:schur-determinant}.
This gives the equation $X-Y=0$ for $B_5$.
\end{example}

Suppose $p+q,p'+q'\leq N$ and put $d=\max(p+q,p'+q')$.
If $S_{p,q}$ and $S_{p',q'}$ have the same restriction to $B_n$, then their difference lies in the kernel of the evaluation map $A_{\leq d}\to\CC^{B_n}$, so it corresponds to a form of degree $d$ in $I_n$.
Lemma~\ref{lem:cyclic-classes} determines when the restrictions agree.

\begin{lemma}
\label{lem:cyclic-classes}
Call two triples of nonnegative integers with sum $N$ equivalent if one is obtained from the other by repeating the cyclic permutation $(p,q,h)\mapsto(h,p,q)$.
For $p+q\leq N$, the restriction of $S_{p,q}$ to $B_n$ depends only on the cyclic class of $(p,q,N-p-q)$.
The restrictions obtained by taking one representative of each cyclic class form a basis of the functions on $B_n$.
\end{lemma}

\begin{proof}
We first explain why alternating functions on $T_n$ describe functions on $B_n$.
A function $f$ on $B_n$ gives the alternating function
$$
\widehat f(z_1,z_2,z_3)=
\begin{cases}
\Delta(z_1,z_2,z_3)f([X:Y:1]) & z_1,z_2,z_3\text{ distinct},\\
0 & \text{otherwise}.
\end{cases}
$$
Conversely, an alternating function on $T_n$ vanishes whenever two entries coincide, since the transposition of those entries fixes the triple and changes the sign of the value.
On triples of distinct entries, division by $\Delta$ gives a symmetric function.
Proposition~\ref{prop:triple-points} identifies the unordered triples with the points of $B_n$, so this constructs the inverse map.
For the restriction $f$ of $S_{p,q}$ to $B_n$ we get $\widehat f=D(p+q+2,q+1,0)|_{T_n}$ by \eqref{eq:schur-determinant}, because this determinant also vanishes on triples with a repeated entry.

Let $\operatorname{Alt}$ be the antisymmetrisation operator
$$
(\operatorname{Alt}\psi)(z_1,z_2,z_3)=\sum_{\pi\in S_3}\operatorname{sgn}(\pi)\,\psi(z_{\pi(1)},z_{\pi(2)},z_{\pi(3)})
$$
on functions on $T_n$.
It satisfies $\operatorname{Alt}\psi=6\psi$ for alternating $\psi$, and $\operatorname{Alt}\chi_e=D(e_1,e_2,e_3)|_{T_n}$ by Lemma~\ref{lem:characters}(iv).
Since the characters span all functions on $T_n$ by Lemma~\ref{lem:characters}(iii), the restricted determinants $D(e_1,e_2,e_3)|_{T_n}$ span the alternating functions.

The group $S_3$ acts on the characters by permuting the entries of their exponent triples.
By Lemma~\ref{lem:characters}(ii), two characters lie in the same orbit if and only if their exponent triples differ by a permutation followed by a simultaneous translation modulo $n$.
If two exponent residues coincide, the determinant vanishes.
Suppose that all three residues are distinct.
By Lemma~\ref{lem:characters}(iv), the coefficient of a character $\chi$ in the restricted determinant is the sum of $\operatorname{sgn}(\pi)$ over the permutations $\pi$ with $\chi_{(e_{\pi(1)},e_{\pi(2)},e_{\pi(3)})}=\chi$.
By Lemma~\ref{lem:characters}(ii), these signs all agree unless some odd permutation preserves the exponent triple up to simultaneous translation modulo $n$.
An odd permutation of three entries is a transposition.
Its fixed entry forces that translation to be zero modulo $n$, after which the two exchanged residues would have to coincide.
Thus the determinant is nonzero and its support in the character basis is the whole $S_3$-orbit of $\chi_e$.
Determinants attached to different character orbits are linearly independent because their supports are disjoint.

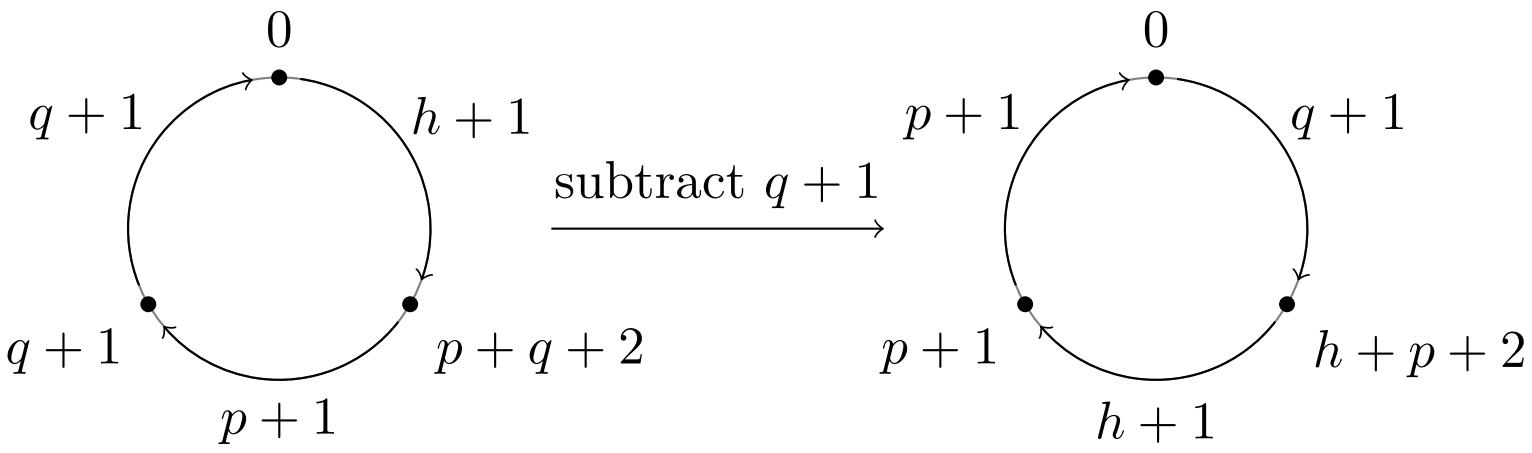
\begin{figure}[!htbp]
\centering
\begin{tikzpicture}[font=\small]
  \foreach \offset/\largest/\midres/\firstgap/\secondgap/\thirdgap in {
      -2.9/{p+q+2}/{q+1}/{p+1}/{q+1}/{h+1},
       2.9/{h+p+2}/{p+1}/{h+1}/{p+1}/{q+1}} {
    \begin{scope}[xshift=\offset cm]
      \draw[gray] (0,0) circle[radius=1cm];
      \draw[->] (-38:1) arc[start angle=-38,end angle=-140,radius=1cm];
      \draw[->] (-158:1) arc[start angle=-158,end angle=-260,radius=1cm];
      \draw[->] (82:1) arc[start angle=82,end angle=-20,radius=1cm];
      \fill (90:1) circle[radius=1.5pt] node[above=2pt] {$0$};
      \fill (-30:1) circle[radius=1.5pt] node[below right=1pt] {$\largest$};
      \fill (-150:1) circle[radius=1.5pt] node[below left=1pt] {$\midres$};
      \node at (-90:1.28) {$\firstgap$};
      \node at (150:1.47) {$\secondgap$};
      \node at (30:1.47) {$\thirdgap$};
    \end{scope}
  }
  \draw[->] (-1.10,0) -- (1.10,0)
    node[midway,above] {subtract $q+1$};
\end{tikzpicture}
\caption{Schematic exponent circles before and after translating $q+1$ to $0$ modulo $n$.}
\label{fig:cyclic-exponent-gaps}
\end{figure}

To describe the character orbits with three distinct exponent residues, place the residues on the circle $\ZZ/n\ZZ$.
Translate one residue to zero and list the representatives in decreasing order as $(p+q+2,q+1,0)$, where $p,q\geq0$ and $p+q\leq N$.
For $h=N-p-q$, the successive gaps in the decreasing direction are $p+1$, $q+1$ and $h+1$ (Figure~\ref{fig:cyclic-exponent-gaps}).

Choosing a different residue to translate to zero rotates the gap list.
For example, subtracting $q+1$ and putting the new representatives in decreasing order gives $(h+p+2,p+1,0)$, with gaps $h+1,p+1,q+1$.
In this change the determinant columns undergo a cyclic permutation, so the determinant is unchanged on $T_n$ by Lemma~\ref{lem:characters}(iv).
Conversely, if two gap lists agree up to a cyclic permutation, align their starting residues by a translation.
Following the three gaps then recovers the same set of residues, so the corresponding characters are in the same $S_3$-orbit.

Thus these character orbits are indexed by the cyclic classes of $(p,q,h)$.
The determinant is independent of the choice of representative in each cyclic class.
Every nonzero determinant is one of these up to sign, so taking one per cyclic class gives a basis of the alternating functions.
For each cyclic class, choose a representative $(p,q,h)$ and take the function $S_{p,q}|_{B_n}$, using the first two entries as the Schur indices.
By \eqref{eq:schur-determinant}, the isomorphism $f\mapsto\widehat f$ sends this function to the restricted determinant $D(p+q+2,q+1,0)|_{T_n}$ chosen for that class.
Since the chosen determinants form a basis of the alternating functions on $T_n$, these restrictions $S_{p,q}|_{B_n}$, one for each cyclic class, form a basis of the functions on $B_n$.
\end{proof}

\subsection{Reduction modulo \texorpdfstring{$Z$}{Z}}

Let $J_n$ be the image of $I_n$ in $R/(Z)=A$.
Since no point of $B_n$ lies on the line $Z=0$, the form $Z$ lies in none of the associated primes $I_P$, $P\in B_n$, of $R/I_n$, so $Z$ is a nonzerodivisor on $R/I_n$.
Consequently $I_n\cap(Z)=ZI_n$, so that $Zf\in I_n$ implies $f\in I_n$.
Let $M_N$ be the monomial ideal of $A$ generated by all $X^pY^q$ for which $\max(2p+q,p+2q)>N$.
For $\lfloor N/3\rfloor<k\leq\lfloor N/2\rfloor$ put
$$
D_k=X^kY^{N-2k}-X^{N-2k}Y^k,
$$
and write $(D_k)$ for the ideal of $A$ generated by all these $D_k$.

\begin{lemma}
\label{lem:reduction}
For every $d\geq0$,
$$
(J_n)_d\subseteq(M_N)_d+\operatorname{span}\{D_k\mid N-k=d\}.
$$
In particular, $J_n\subseteq M_N+(D_k)$.
\end{lemma}

\begin{proof}
Let $K_d\subseteq A_{\leq d}$ be the kernel of the evaluation map $A_{\leq d}\to\CC^{B_n}$, and for $f\in A_{\leq d}$ let $f_{[d]}\in A_d$ be its homogeneous component of degree $d$.
If $F\in R_d$ dehomogenises to $f=F(X,Y,1)$, then $F(X,Y,0)=f_{[d]}$.
Since dehomogenisation identifies $(I_n)_d$ with $K_d$, this gives
$$
(J_n)_d=\{f_{[d]}\mid f\in K_d\}.
$$
For $d>N$ there is nothing to prove, because every monomial $X^pY^q$ of degree $d$ satisfies $\max(2p+q,p+2q)\geq p+q>N$, so that $(M_N)_d=A_d$.

Let $d\leq N$ and write $f\in K_d$ in the basis of Schur polynomials as $f=\sum_{p+q\leq d}a_{p,q}S_{p,q}$, so that $f_{[d]}=\sum_{p+q=d}a_{p,q}X^pY^q$.
By Lemma~\ref{lem:cyclic-classes}, for every cyclic class the sum of the $a_{p,q}$ over the pairs $(p,q)$ with $p+q\leq d$ and $(p,q,N-p-q)$ in that class is zero.
Fix $p+q=d$ with $X^pY^q\notin M_N$ and put $h=N-d$, so that $h\geq\max(p,q)$.
A cyclic shift $(p',q',h')$ of $(p,q,h)$ with $p'+q'\leq d$ has $h'=N-p'-q'\geq h$.
Since $h$ is a largest entry of the triple, this forces $h'=h$ and $p'+q'=d$.
Hence the condition for the class of $(p,q,h)$ involves only the coefficients of the distinct triples in its cyclic class with $h$ in the last position.
If there is only one such triple, which happens when $h$ is the unique largest entry or when all three entries are equal, the condition reads $a_{p,q}=0$.
If the largest entry occurs exactly twice, the class is that of $(k,N-2k,k)$ with $k=h>N/3$ and $d=N-k$, and the condition reads $a_{k,N-2k}+a_{N-2k,k}=0$.
Therefore
$$
f_{[d]}=\sum_{\substack{p+q=d\\ X^pY^q\in M_N}}a_{p,q}X^pY^q+\sum_{N-k=d}a_{k,N-2k}D_k,
$$
which proves the claim.
\end{proof}

For $n\geq4$ we set $m=\lfloor N/2\rfloor+1$.
Then $2m>N$, so $X^m$ and $Y^m$ lie in $M_N$.

\begin{lemma}
\label{lem:monomials}
For $n\geq4$,
$$
M_N\subseteq\bigl(X^m,\,Y^m\bigr)+(D_k).
$$
\end{lemma}

\begin{proof}
Denote the ideal on the right by $\mathfrak a$.
Interchanging $X$ and $Y$ maps $\mathfrak a$ to itself, since it exchanges $X^m$ and $Y^m$ and sends each $D_k$ to $-D_k$.
Let $X^pY^q$ be a monomial with $\max(2p+q,p+2q)>N$.
We show $X^pY^q\in\mathfrak a$ by descending induction on $\max(p,q)$.
If $\max(p,q)\geq m$, then $X^m$ or $Y^m$ divides $X^pY^q$.
Otherwise, by symmetry we may assume $p\geq q$, so that $p\leq m-1=\lfloor N/2\rfloor$ and $2p+q\geq N+1$.
Then $3p\geq2p+q\geq N+1$, so $\lfloor N/3\rfloor<p\leq\lfloor N/2\rfloor$ and $D_p$ is defined.
Put $b=N-2p\geq0$, so that $q\geq b+1$.
Since $YD_p=X^pY^{b+1}-X^bY^{p+1}$, we get
$$
X^pY^q=Y^{q-b-1}\cdot YD_p+X^bY^c,
\qquad c=p+q-b.
$$
The monomial $X^bY^c$ satisfies $b+2c=2(2p+q)-N>N$, and $c-p=2p+q-N\geq1$, so $\max(b,c)>p=\max(p,q)$.
By induction, $X^bY^c\in\mathfrak a$, and hence $X^pY^q\in\mathfrak a$.
\end{proof}

\subsection{Generators and initial degree}

We homogenise $S_{p,q}$ by setting
$$
\widetilde S_{p,q}=Z^{p+q}S_{p,q}(X/Z,Y/Z).
$$
Thus $\widetilde S_{p,q}\in R_{p+q}$ is the form that dehomogenises to $S_{p,q}\in A_{\leq p+q}$.
For $n\geq4$, with $m=\lfloor N/2\rfloor+1$ as above, we have $m\leq N$ and $2m-N\in\{1,2\}$, and we define the degree-$m$ forms
$$
\begin{aligned}
U_n&=\widetilde S_{m,0}-Z^{2m-N}\widetilde S_{0,N-m},\\
V_n&=\widetilde S_{0,m}-Z^{2m-N}\widetilde S_{N-m,0}.
\end{aligned}
$$
For $\lfloor N/3\rfloor<k\leq\lfloor N/2\rfloor$ let
$$
G_k=\widetilde S_{k,N-2k}-\widetilde S_{N-2k,k},
\qquad \deg G_k=N-k.
$$
Under the isomorphisms $R_d\cong A_{\leq d}$, the forms $U_n$, $V_n$ and $G_k$ correspond to $S_{m,0}-S_{0,N-m}$ and $S_{0,m}-S_{N-m,0}$ in $A_{\leq m}$ and to $S_{k,N-2k}-S_{N-2k,k}$ in $A_{\leq N-k}$.
The powers of $Z$ only adjust the degrees.

\begin{theorem}
\label{thm:generators}
For $n\geq4$, the forms $U_n$, $V_n$ and $G_k$ with $\lfloor N/3\rfloor<k\leq\lfloor N/2\rfloor$ generate $I_n$, and they have integer coefficients.
Their reductions modulo $Z$ are $X^m$, $Y^m$ and $D_k$.
\end{theorem}

\begin{proof}
The Schur recurrences show that all $S_{p,q}$ have integer coefficients, and the generator formulas preserve this property.

The forms $U_n$, $V_n$ and $G_k$ lie in $I_n$.
Since $(I_n)_d$ corresponds to the kernel of the evaluation map on $A_{\leq d}$, it suffices to check that the corresponding differences of Schur polynomials vanish on $B_n$, which follows from Lemma~\ref{lem:cyclic-classes}.
Indeed, $(m,0,N-m)$ and $(0,N-m,m)$ are cyclic shifts of each other, so $S_{m,0}$ and $S_{0,N-m}$ agree on $B_n$, and similarly for $V_n$.
For $G_k$ one uses the cyclic shifts $(k,N-2k,k)$ and $(N-2k,k,k)$.
Setting $Z=0$ shows that the reductions of $U_n,V_n,G_k$ modulo $Z$ are $X^m,Y^m,D_k$, respectively.

Write $E_1,\dots,E_s$ for the forms $U_n$, $V_n$ and $G_k$, and $\overline E_j$ for their reductions modulo $Z$.
The ideal $\mathfrak a=(X^m,Y^m)+(D_k)$ generated by the $\overline E_j$ is contained in $J_n$.
By Lemmas~\ref{lem:reduction} and~\ref{lem:monomials}, $J_n\subseteq M_N+(D_k)\subseteq\mathfrak a$, hence $J_n=\mathfrak a$.

Let $I'\subseteq I_n$ be the ideal generated by $E_1,\dots,E_s$.
We show $(I_n)_d\subseteq I'$ by induction on $d$, the case $d=0$ being trivial since $(I_n)_0=0$.
Let $F\in(I_n)_d$.
Its reduction $F(X,Y,0)$ lies in $(J_n)_d=\mathfrak a_d$, so
$$
F(X,Y,0)=\sum_j c_j\overline E_j,
$$
where $c_j\in A\subset R$ is homogeneous of degree $d-\deg E_j$, with $c_j=0$ if $d<\deg E_j$.
Then $F-\sum_jc_jE_j\in I_n$ vanishes for $Z=0$, so it equals $ZF'$ for a form $F'$ of degree $d-1$.
Since $I_n\cap(Z)=ZI_n$, we have $F'\in(I_n)_{d-1}\subseteq I'$ by induction, and hence $F\in I'$.
\end{proof}

\begin{corollary}
\label{cor:initial-degree}
For $n\geq4$, the initial degree of $I_n$ is
$$
\alpha(I_n)=\left\lfloor\frac n2\right\rfloor-1.
$$
Moreover, $\alpha(I_n^2)=2\alpha(I_n)<n$, so that $(I_n^2)_n\neq0$.
\end{corollary}

\begin{proof}
The initial degree of a homogeneous ideal is the least degree of an element of any homogeneous generating set, so it can be read off from Theorem~\ref{thm:generators}.
If $n=2r+1\geq5$, then $N=2r-2$, the form $G_{r-1}$ has degree $r-1$, and every other generator has degree at least $r-1$.
If $n=2r\geq4$, then $U_n$ and $V_n$ have degree $m=r-1$, and every $G_k$ has degree $N-k\geq N-\lfloor N/2\rfloor=r-1$.
Finally, every product of two forms in $I_n$ has degree at least $2\alpha(I_n)$, and the square of a nonzero form of degree $\alpha(I_n)$ is nonzero.
Hence $\alpha(I_n^2)=2\alpha(I_n)$, which is less than $n$ by the formulas above.
\end{proof}

\section{The line product and noncontainment}
\label{sec:noncontainment}

\subsection{The line product and the evaluation points}

The power map $[n]\colon \TT\to \TT$, $z\mapsto(z_1^n,z_2^n,z_3^n)$, is an \'etale cover of degree $n^2$ with kernel $T_n$.
It commutes with the permutations of the roots and hence descends to a polynomial map $\Psi_n=(X_n,Y_n)$ on the coefficient plane.
Explicitly, $X_n(\rho(z))=\sum_i z_i^n$ and $Y_n(\rho(z))=\sum_i z_i^{-n}$.
These are the type $A_2$ power-sum polynomials, which occur among the generalized Chebyshev polynomials~\cite[Example~2.7]{HubertMetzlaffRiener2024}.
The two maps and the quotient fit into the commutative diagram
$$
\begin{tikzpicture}[x=2.15cm,y=1.1cm,baseline=(current bounding box.center)]
  \node (s) at (0,1) {$\TT$};
  \node (t) at (1,1) {$\TT$};
  \node (a) at (0,0) {$\mathbb A^2_{\CC}$};
  \node (b) at (1,0) {$\mathbb A^2_{\CC}$};
  \draw[->] (s)--node[above] {$[n]$} (t);
  \draw[->] (s)--node[left] {$\rho$} (a);
  \draw[->] (t)--node[right] {$\rho$} (b);
  \draw[->] (a)--node[below] {$\Psi_n$} (b);
\end{tikzpicture}
$$

The preimage of $(1,1,1)$ under $[n]$ is $T_n$.
More generally, for any cube root of unity $\eta$, the preimage of $(\eta,\eta,\eta)$ consists of the triples with $z_i^n=\eta$ for all $i$.
Thus, as sets,
$$
B_n=\Psi_n^{-1}(\kappa_1)\setminus\mathcal D,
\qquad
\rho\big([n]^{-1}(\eta,\eta,\eta)\big)=\Psi_n^{-1}(\kappa_\eta).
$$
The second equality holds because the ordered-root fiber of $\kappa_\eta$ consists of just $(\eta,\eta,\eta)$.

Identify $\rho(z)$ with the point $P(z)=[X:Y:1]$ in the affine chart.
For each $u\in\ZZ/n\ZZ$ we have $\ell_u(P(z))=-\prod_{j=1}^3(\vareps^u-z_j)$.
Using $\prod_u(T-\vareps^u)=T^n-1$, we obtain
\begin{equation}
\label{eq:line-product-roots}
F_n(P(z))=\prod_{j=1}^3(z_j^n-1)
=\sum_{j=1}^3 z_j^n-\sum_{j=1}^3 z_j^{-n}.
\end{equation}
The last equality uses $z_1z_2z_3=1$.
In particular, $F_n(X,Y,1)=X_n-Y_n$ is the pullback of $X-Y$ by $\Psi_n$.

Let $\omega$ be a primitive cube root of unity.
For $\eta\in\{\omega,\omega^{-1}\}$ set $T_{n,\eta}=[n]^{-1}(\eta,\eta,\eta)$.
Each such set is a coset of $T_n$ and has $n^2$ elements.
All three coordinates have modulus one, so $P(z)$ lies in the real affine chart of Section~\ref{sec:cyclotomic-coordinates}.
Inverting the three roots interchanges the two sets and swaps $X$ and $Y$, which is reflection across the $x$-axis in the real chart.
All evaluation points lie off the arrangement, since none of the three roots is an $n$th root of unity.

For a Laurent polynomial $f$ in $z_1,z_2,z_3$ and a form $H$, define
$$
\langle f\rangle_\eta=\frac{1}{n^2}\sum_{z\in T_{n,\eta}} f(z),
\qquad
\mathcal A_\eta(H)=\big\langle\Delta(z)^2 H(P(z))\big\rangle_\eta.
$$
The average is the normalized trace along $[n]$, evaluated at $(\eta,\eta,\eta)$.
The weight $\Delta^2=\rho^*\delta$ is the pullback of the branch discriminant, and its two factors of $\Delta$ clear the denominators in a product of two Schur expressions.
The point and weight depend only on the unordered roots.
Triples with a repeated root contribute zero.
Since every point outside $\mathcal D$ has six ordered preimages under $\rho$, we can equivalently write
$$
\mathcal A_\eta(H)=\frac{6}{n^2}
\sum_{(X,Y)\in\Psi_n^{-1}(\kappa_\eta)\setminus\mathcal D}
\delta(X,Y)H(X,Y,1).
$$
Thus the two functionals are weighted sums of evaluations at points of the coefficient plane, with the branch curve removed.

For a monomial $z^e=z_1^{e_1}z_2^{e_2}z_3^{e_3}$, its average is zero unless $e_1\equiv e_2\equiv e_3\pmod n$.
Indeed, $z^e=z_1^{e_1-e_3}z_2^{e_2-e_3}$, and the sums over the $n$ choices of each of $z_1$ and $z_2$ then give the geometric-series criterion.
In particular, for each $i$ we have $\langle z_i^n\rangle_\eta=\eta$.

To compute $\langle\Delta^2\rangle_\eta$, expand $\Delta=D(2,1,0)$ in its six terms.
Each exponent in a product of two such terms lies between $0$ and $4$, so for $n\geq5$ congruent exponents must be equal.
Their sum is six, so the common exponent must be two.
For each of the six terms the unique partner is obtained by exchanging its exponents $0$ and $2$.
The two signs are opposite, and the resulting monomial is $(z_1z_2z_3)^2=1$.
Hence $\langle\Delta^2\rangle_\eta=-6$.
By \eqref{eq:line-product-roots}, $F_n$ is constant on each of the two sets, and
\begin{equation}
\label{eq:line-product-averages}
\mathcal A_\eta(F_n)=-6(\eta-1)^3.
\end{equation}
These two values are nonzero and opposite, since $(\eta-1)^3=3(\eta-\eta^{-1})$.

\subsection{The two averages on the ordinary square}

For a generator $E$ in Theorem~\ref{thm:generators}, write $d=\deg E$.
Using the determinant formula \eqref{eq:schur-determinant}, we can write
\begin{equation}
\label{eq:generator-shifted-column}
\Delta(z)E(P(z))=\sigma_E\bigl(D(b,0,a)-D(b,0,a-n)\bigr),
\end{equation}
where $a,b$ and $\sigma_E$ are given by
$$
\begin{array}{c|c|c|c|c}
 E & d & a & b & \sigma_E\\ \hline
 U_n & m & m+2 & 1 & 1\\
 V_n & m & n-m-1 & 1 & -1\\
 G_k & N-k & n-k-1 & n-2k-2 & 1
\end{array}
$$
For example, for $G_k$ we cyclically permute the first determinant $D(n-k-1,n-2k-2,0)$.
Subtracting $k+1$ from all three exponents of the second determinant $D(n-k-1,k+1,0)$ gives $D(b,0,a-n)$.
The common shift preserves the determinant since $z_1z_2z_3=1$.
For $U_n$ the corresponding operations are the same cyclic permutation and a shift of the second determinant by $-(n-m-2)$.
For $V_n$ we shift the first determinant by $-(m+1)$ and cyclically permute the second one, which accounts for the displayed sign.
These identities hold also at repeated roots, where both sides vanish.

Two bounds from the table will be used below.
For each generator $E$ we have
\begin{equation}
\label{eq:evaluation-exponent-bounds}
n-d-2\leq a-b<a\leq d+2,
\qquad d-b\geq3.
\end{equation}
For $U_n,V_n$ these follow from $2m>n-3$ and $m\geq5$.
For $G_k$ the outside inequalities in the first chain are equalities, the middle one holds because $b=n-2k-2\geq1$ for $k\leq\lfloor(n-3)/2\rfloor$, and $d-b=k-1\geq3$ since $k>\lfloor (n-3)/3\rfloor\geq3$ for $n\geq12$.

\begin{lemma}
\label{lem:square-evaluation-averages}
For $n\geq12$ and any $H\in(I_n^2)_n$ we have
$$
\mathcal A_\omega(H)=\mathcal A_{\omega^{-1}}(H).
$$
\end{lemma}

\begin{proof}
By Theorem~\ref{thm:generators}, $(I_n^2)_n$ is spanned by the products $H=hEE'$, where $E$ and $E'$ are generators of degrees $d$ and $d'$ with $d+d'\leq n$, and $h$ runs through all monomials in $X,Y,Z$ of degree $s=n-d-d'$.
It therefore suffices to prove the equality for such a product.
Use $a,b$ for the indices of $E$ in the table and $a',b'$ for those of $E'$.
On $T_{n,\eta}$ the column with exponent $a-n$ is $\eta^{-1}$ times the column with exponent $a$.
It follows from \eqref{eq:generator-shifted-column} that
$$
\mathcal A_\eta(hEE')
=\sigma_E\sigma_{E'}(1-\eta^{-1})^2
\big\langle h(P(z))D(b,0,a)D(b',0,a')\big\rangle_\eta.
$$
We now show that every term surviving in the average on the right has value $\eta$.
In a monomial from $h(P(z))$ any two exponents differ by at most $s$, since each factor $X(P(z))$ or $Y(P(z))$ contributes at most one to their difference.

Consider a term of the product of the two determinants and $h(P(z))$.
In the first determinant one of the variables receives the exponent $a$, and in the second one of them receives $a'$.
If those two variables are distinct, compare the exponent of the variable receiving $a$ with that of the variable receiving neither $a$ nor $a'$.
The first exponent is $a$, plus $0$ or $b'$ from the second determinant, plus its exponent in the monomial from $h(P(z))$.
The second is $0$ or $b$, plus the other one of $0$ and $b'$, plus its exponent in that monomial.
Hence their difference lies between $(a-b)-b'-s$ and $a+b'+s$, and so between $n-d-2-b'-s$ and $d+2+b'+s$ by \eqref{eq:evaluation-exponent-bounds}.
This interval is
$$
[d'-b'-2,\ n-(d'-b'-2)]\subseteq[1,n-1].
$$
Thus the two exponents are incongruent modulo $n$, and the term contributes zero to the average.

Suppose that the same variable receives both $a$ and $a'$.
The other two exponents differ by at most $b+b'+s=n-(d-b)-(d'-b')\leq n-6$.
If all three exponents are congruent modulo $n$, those other two are therefore equal.
The exponent of the first variable exceeds either of them by an amount in
$$
[(n-d-2)+(n-d'-2)-s,\ (d+2)+(d'+2)+s]=[n-4,n+4].
$$
The only multiple of $n$ in this interval is $n$.
Since $z_1z_2z_3=1$, the monomial reduces to $z_i^n$, where $i$ is the position receiving both $a$ and $a'$.
Its value on $T_{n,\eta}$ is $\eta$.

Consequently $\langle h(P(z))D(b,0,a)D(b',0,a')\rangle_\eta$ is a constant multiple of $\eta$, with the constant independent of $\eta$.
The factor $\eta(1-\eta^{-1})^2=\eta+\eta^{-1}-2$ has the same value at $\omega$ and $\omega^{-1}$.
This proves the equality for every spanning product $hEE'$.
\end{proof}

\begin{remark}
\label{rem:sharpness}
The hypothesis $n\geq12$ ensures the bound $d-b\geq3$ in \eqref{eq:evaluation-exponent-bounds}.
For $9\leq n\leq11$, the generator $G_3$ has $d-b=2$, so in the first case of the proof the lower bound for the difference of the two exponents can be zero.
In fact, the conclusion of Lemma~\ref{lem:square-evaluation-averages} cannot hold for $5\leq n\leq11$.
Indeed, \eqref{eq:line-product-averages} holds for every $n\geq5$, whereas $F_n\in I_n^{(3)}\subseteq I_n^2$ for these values of $n$ by Kabat~\cite{Kabat2023}.
\end{remark}

\begin{theorem}
\label{thm:noncontainment}
For every $n\geq12$ the line product satisfies $F_n\in I_n^{(3)}\setminus I_n^2$.
In particular, $I_n^{(3)}\not\subseteq I_n^2$.
\end{theorem}

\begin{proof}
Exactly three arrangement lines pass through each point of $B_n$, so $F_n$ belongs to $I_n^{(3)}$.
By \eqref{eq:line-product-averages}, the two averages of $F_n$ are different.
Lemma~\ref{lem:square-evaluation-averages} therefore gives $F_n\notin (I_n^2)_n$, and hence $F_n\notin I_n^2$, since $F_n$ is a form of degree $n$.
\end{proof}


\providecommand{\bysame}{\leavevmode\hbox to3em{\hrulefill}\thinspace}
\providecommand{\MR}{\relax\ifhmode\unskip\space\fi MR }
\providecommand{\MRhref}[2]{%
  \href{http://www.ams.org/mathscinet-getitem?mr=#1}{#2}
}

\end{document}